\documentclass[11pt]{article}
\pdfoutput=1
\usepackage[a4paper,margin=1in]{geometry}
\usepackage[T1]{fontenc}
\usepackage{lmodern}
\usepackage{amsmath,amssymb,amsthm,graphicx}
\usepackage[colorlinks=true,linkcolor=blue,citecolor=blue,urlcolor=blue]{hyperref}
\hypersetup{pdftitle={Radon partitions and chiral reconstructions},pdfauthor={Michael Werman}}
\newcommand{\doi}[1]{\href{https://doi.org/#1}{doi:#1}}
\theoremstyle{plain}
\newtheorem{theorem}{Theorem}
\newtheorem{lemma}[theorem]{Lemma}
\newtheorem{corollary}[theorem]{Corollary}
\newtheorem{proposition}[theorem]{Proposition}
\newtheorem{observation}[theorem]{Observation}
\theoremstyle{definition}
\newtheorem{remark}[theorem]{Remark}

\title{Radon partitions and chiral reconstructions:\\ when do images of $d+2$ points come from a real scene?}
\author{Michael Werman\\
\small School of Computer Science and Engineering\\[-0.8ex]
\small The Hebrew University of Jerusalem\\[-0.8ex]
\small Jerusalem, Israel\\
\small\tt michael.werman@mail.huji.ac.il}
\date{}

\newcommand{\R}{\mathbb{R}}
\newcommand{\sgn}{\operatorname{sign}}
\newcommand{\tx}{\tilde{x}}
\newcommand{\tX}{\tilde{X}}

\begin{document}
\maketitle

\begin{abstract}
When do several images of $d+2$ corresponding points in $\mathbb{R}^d$ admit a chiral reconstruction, one in which every point lies in front of every camera and all cameras have the handedness of physical cameras? A pinhole camera maps convex combinations of points in front of it to convex combinations of their images, so generic images of a real scene must share a Radon partition. We prove that, for any number of views, sharing a Radon partition is necessary and sufficient for a reconstruction with positive depths. A shared Radon partition, however, does not control the handedness of the cameras. For two or three generic views, uncalibrated cameras can always be chosen to have the same handedness, so a shared Radon partition is necessary and sufficient for a chiral reconstruction. For four views this fails, and the chirotopes of the four images do not even determine whether a chiral reconstruction exists.


\end{abstract}

\section{Introduction}

A camera sees only what is in front of it. The equations of multiview geometry do not know this: they are equally satisfied by reconstructions in which some points lie behind a camera. A reconstruction with every point in front of every camera, by cameras with the handedness of physical ones, is called \emph{chiral} \cite{Hartley98}. For a few points seen by uncalibrated cameras this distinction matters: two images of five points always have reconstructions that ignore the signs of the depths, but they need not have a chiral one \cite{PST,Werner03a}. Agarwal, Pryhuber, Sinn and Thomas \cite{APST} describe the chiral domain of a given camera arrangement, for any number of points; here the cameras are unknown, and the question is whether any exist.

We work in any dimension $d\ge2$: a scene of $d+2$ points in $\R^d$, photographed by cameras with images in $\R^{d-1}$ ($d=3$ is ordinary photography). By Radon's theorem \cite{Radon}, any $d+2$ points in $\R^d$ can be split into two groups whose convex hulls intersect. Such a split is a \emph{Radon partition}; we record it by its sign vector $\sigma\in\{+,-\}^{d+2}$, with $\sigma_i=+$ for the points of one group and $\sigma_i=-$ for the other, up to a global sign. A camera keeps it, because a weighted average of points in front of the camera is mapped to a weighted average of their images (Lemma~\ref{lem:dep}). So generic images of a real scene share a Radon partition.

Write $\tx=(x,1)$. An image is \emph{generic} if no $d$ of its points lie on a hyperplane (for $d=3$: no three on a line). Its \emph{chirotope} is the list of signs of the determinants $\det(\tx_{a_1},\dots,\tx_{a_d})$, $a_1<\dots<a_d$; for $d=3$ it records which way each triple of points turns.

A camera is a matrix $P=[M\mid m]$ with $\det M\ne0$ (Section~\ref{sec:depths}). It maps a point $X$ to $x$ when $P(X,1)=z\,(x,1)$; $z$ is the \emph{depth} of $X$, and $X$ is in front of the camera when $z>0$. The matrix $P$ is taken up to a positive factor, which multiplies all its depths; only their signs matter, and a negative factor would change them. We place no other restriction on $M$, so the cameras are uncalibrated; a non-existence result therefore also holds for calibrated cameras, but an existence result need not. Physical cameras have $\det M>0$, and we call cameras with $\det M<0$ mirror cameras. A \emph{reconstruction} of $n$ images of $d+2$ points, with known correspondences (the $i$th points of all images are images of the same scene point), is a scene $X_1,\dots,X_{d+2}$ and $n$ cameras such that camera $j$ maps $X_i$ to the $i$th point of image $j$. It is \emph{chiral} if every point is in front of every camera and every camera has $\det M>0$. Theorem~\ref{thm:A} allows mirror cameras as well; the difference is the subject of Theorems~\ref{thm:B} and~\ref{thm:C}. Fewer points carry no information: the $d+1$ vertices of a simplex satisfy no affine relation, and any number of generic images of $d+1$ points have a chiral reconstruction, since the scene can be any simplex and the depths, chosen freely, can make every camera have $\det M>0$. A generic scene of $d+2$ points satisfies exactly one affine relation, up to a factor, and the signs of its coefficients are the Radon partition.

\begin{theorem}[depths]\label{thm:A}
Any number of generic images of $d+2$ points have a reconstruction with every point in front of every camera if and only if they share a Radon partition.
\end{theorem}

So generic images have a chiral reconstruction only if they share a Radon partition. The next two theorems ask when this is enough.

\begin{theorem}[two and three views]\label{thm:B}
Two or three generic images of $d+2$ points have a chiral reconstruction if and only if they share a Radon partition.
\end{theorem}

\begin{figure}[ht]
\centering\includegraphics[width=\textwidth]{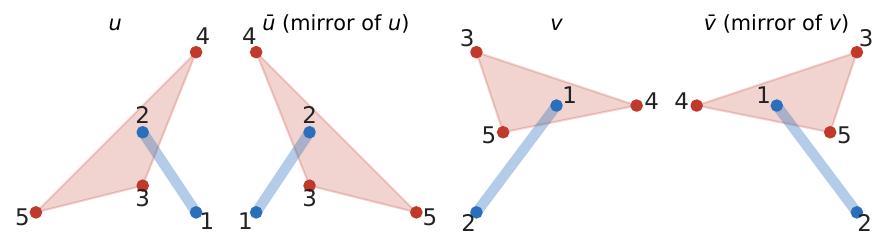}
\caption{Four images used in the proof of Theorem~\ref{thm:C} for $d=3$: $u=\bigl((3,-3),(1,0),(1,-2),(3,3),(-3,-3)\bigr)$, $v=\bigl((0,1),(-3,-3),(-3,3),(3,1),(-2,0)\bigr)$ and their mirror images $\bar u$, $\bar v$. All four share exactly one Radon partition: the segment joining points $1$ and $2$ meets the triangle with vertices $3,4,5$. Reflection keeps the Radon partitions but reverses the preferred handedness (Lemma~\ref{lem:kinds}).}
\label{fig:four}
\end{figure}

\begin{theorem}[four views]\label{thm:C}
For every $d\ge2$ there are four generic images of $d+2$ points that share a Radon partition but have no chiral reconstruction (Figures~\ref{fig:four} and~\ref{fig:line}).
\end{theorem}

The images we construct share exactly one Radon partition. By Theorems~\ref{thm:A} and~\ref{thm:B}, they have a reconstruction with every point in front of every camera, and every three of them have a chiral reconstruction. The proof uses only the chirotopes of the images, so any four images with the same chirotopes have the same properties; in particular, so do all images near these. The signs in the chirotopes matter for this example. The \emph{mirror image} of an image is its reflection in a hyperplane of $\R^{d-1}$; it has the same Radon partitions but the opposite chirotope, and replacing one of the four images by its mirror image destroys the example.

Werner \cite{Werner03b} studied which images come from a real scene through conditions in the language of oriented matroids, on the chirotopes of the images. By Theorem~\ref{thm:B}, for two or three views of $d+2$ points chiral reconstructibility is such a condition, and the obstruction of Theorem~\ref{thm:C} is one too. In general, however, it is not.

\begin{theorem}[chirotopes do not decide four views]\label{thm:D}
For every $d\ge2$ there are two sets of four generic images of $d+2$ points that share exactly one Radon partition and have the same chirotopes image by image, such that the first set has a chiral reconstruction and the second has none.
\end{theorem}

So the chirotopes do not decide whether given images have a chiral reconstruction. They do decide, by a linear test, whether \emph{some} images with these chirotopes have one (Proposition~\ref{prop:decide}).

\paragraph{How the proofs go.} Three facts, proved below, explain Theorems~\ref{thm:A}--\ref{thm:C}.
\begin{enumerate}
\item \emph{A generic scene of $d+2$ points has one combinatorial invariant: its Radon partition $\sigma$.} The points satisfy one linear relation $\sum_iq_i(X_i,1)=0$, unique up to a factor, and its coefficients, the \emph{Radon coefficients}, have $\sgn q_i=\sigma_i$. Two generic scenes differ by an affine map exactly when their Radon coefficients are proportional, so up to affine maps the Radon coefficients are all there is to know about the scene.
\item \emph{Depths are decided image by image, by $\sigma$ alone.} A camera with every point in front sees the scene's dependency, rescaled by the positive depths, as a dependency of the image (Lemma~\ref{lem:dep}). Conversely, for any scene with Radon partition $\sigma$, every dependency of an image with signs $\sigma$ comes, with finitely many exceptions up to scale, from one camera with every point in front. So positive depths amount to a shared $\sigma$ (Theorem~\ref{thm:A}), whatever the number of images.
\item \emph{Positive depths leave one sign per camera, its handedness, which Radon partitions do not record.} A camera is ordinary or a mirror camera according to the sign of $\det M$, its handedness. A chiral reconstruction needs all cameras to be ordinary, but since reflecting the scene swaps the two kinds, it is enough that all cameras have the same handedness. For a given scene, the cameras that produce one image with every point in front form a one-parameter family, and near the two ends of this family the handedness is forced by the image alone. If the handedness agrees at the two ends, the image has a \emph{preferred handedness}. Cameras of the other handedness can still produce the image, but only for scenes $q$ in an open set $U$ (Figures~\ref{fig:family} and~\ref{fig:hand}). A mirror image has the same set $U$ but the opposite preference.
\end{enumerate}
So a chiral reconstruction chooses one handedness $h$ for all cameras, and then the scene must lie in the set $U$ of every image that prefers the other handedness. With two or three images, for some $h$ all but at most one of the images have cameras of handedness $h$ for every scene, and the scene can be put in the set $U$ of the remaining image, if there is one: this gives Theorem~\ref{thm:B}. With four images $u$, $\bar u$, $v$, $\bar v$, where $\bar u$ and $\bar v$ are mirror images, whichever $h$ is chosen, one of $u,\bar u$ and one of $v,\bar v$ prefer the other handedness, so the scene would have to lie in both $U_u$ and $U_v$. Theorem~\ref{thm:C} uses images $u$ and $v$ for which these sets are disjoint.

Theorem~\ref{thm:D} is about the sets $U$. The chirotope of an image determines an order of its points, and with it a larger set containing $U$, described by partial sums of the Radon coefficients in this order (Proposition~\ref{prop:partial}). The set $U$ itself depends on finer data, and this is what Theorem~\ref{thm:D} exploits: the four images we use have a chiral reconstruction exactly when $r+r'<1$, where $r$ and $r'$ are numerical invariants of two of the images (cross-ratios, for $d=2$) that can be varied without changing the chirotopes.

Section~\ref{sec:depths} proves Theorem~\ref{thm:A}. Section~\ref{sec:one} describes all cameras for one image and their handedness, Section~\ref{sec:three} proves Theorem~\ref{thm:B}, and Section~\ref{sec:four} proves Theorems~\ref{thm:C} and~\ref{thm:D}.

\paragraph{Earlier work.} Werner \cite{Werner03a} gave an algorithm, based on the admissible regions of the epipoles, deciding whether five points in two images admit an orientation-consistent reconstruction, which for ordinary pinhole cameras is a chiral one. In \cite{Werner03b} he set such questions in the language of oriented matroids \cite{OMbook}. For five points in two images, he found by exhaustive enumeration that his constraint is equivalent to a purely combinatorial condition, for which he had no simple explanation. Proposition~\ref{prop:werner} shows that his combinatorial condition is exactly the shared Radon partition, and states it for every $d$; Theorem~\ref{thm:B} shows that it decides feasibility. Pryhuber, Sinn and Thomas \cite{PST} give a two-view test for five points by signs of products of determinants; Proposition~\ref{prop:det} shows that their test is the shared Radon partition written in determinants, so with Theorem~\ref{thm:B} their criterion extends to every $d$. Werner also showed \cite[\S6.4]{Werner03b} that for five points in three images the pairwise conditions do not imply the three-view condition; Theorem~\ref{thm:B} identifies the three-view condition and turns it into a finite test: do the three images share one of their five Radon partitions?

\section{Dependencies, cameras, and depths}\label{sec:depths}

\paragraph{Dependencies.} For scene points $X_i\in\R^d$ and image points $x_i\in\R^{d-1}$ ($i=1,\dots,d+2$), the \emph{dependency spaces} are
\[
L=\Bigl\{\lambda\in\R^{d+2}: \sum_i \lambda_i\tX_i=0\Bigr\},\qquad
W=\Bigl\{w\in\R^{d+2}: \sum_i w_i\tx_i=0\Bigr\}.
\]
As the last coordinate of every $\tX_i$ and $\tx_i$ is $1$, the coefficients of every dependency sum to $0$. A scene is \emph{generic} if no $d+1$ of its points lie on a hyperplane; then $L$ is a line spanned by a vector without zero entries. For a generic image, $W$ is a plane and no nonzero $w\in W$ has two zero entries. Any $d+1$ of the vectors $\tx_i\in\R^d$ satisfy one linear relation, unique up to a factor, whose coefficients Cramer's rule gives as determinants. For example, for $d=2$ the image points $x_i$ are numbers on a line and $\tx_i=(x_i,1)$; three of them satisfy
\[
-\begin{vmatrix}x_b&x_c\\1&1\end{vmatrix}\tx_a+\begin{vmatrix}x_a&x_c\\1&1\end{vmatrix}\tx_b-\begin{vmatrix}x_a&x_b\\1&1\end{vmatrix}\tx_c=0,
\]
and if $x_a<x_b<x_c$ the middle point gets the sign opposite to the outer two. In general, leave out one point, say point $k$: the \emph{Cramer dependency} $C^{(k)}$ of the remaining $d+1$ points has $C^{(k)}_k=0$ and, for $i\ne k$, $C^{(k)}_i=(-1)^{p}\det(\tx_m)_{m\ne i,k}$, where $p\in\{1,\dots,d+1\}$ is the position of $i$ in the increasing list of indices other than $k$, and the columns are in increasing order (for $d=2$ and $a<b<c$ these are the coefficients just displayed); it lies in $W$, since a determinant with a repeated row vanishes. The scene's Cramer dependency $\Lambda\in L$, $\Lambda_i=(-1)^i\det(\tX_m)_{m\ne i}$, is defined in the same way.

\paragraph{Radon vectors.} For images in special position we also allow points to be left out. A \emph{Radon vector} of a configuration $y_1,\dots,y_{d+2}$ (scene or image points) is a nonzero $\tau\in\{+,-,0\}^{d+2}$ such that the points with $\tau_i=+$ and those with $\tau_i=-$ have a common weighted average with positive weights:
\[
\sum_{\tau_i=+}\lambda_iy_i=\sum_{\tau_i=-}\lambda_iy_i,\qquad \lambda_i>0,\qquad \sum_{\tau_i=+}\lambda_i=\sum_{\tau_i=-}\lambda_i=1 ;
\]
the points with $\tau_i=0$ are left out. We write $\tau$ for sign vectors that may have zeros, and keep $\sigma$ for Radon partitions. Sign vectors are taken up to a global sign, and several images \emph{share} $\tau$ if the same $\tau$ is a Radon vector of each. Setting $w_i=\tau_i\lambda_i$ turns a common average into a dependency $\sum_iw_i(y_i,1)=0$ with $\sgn w=\tau$; conversely, dividing a dependency by the sum of its positive entries gives a common average. So
\[
\{\text{Radon vectors}\}=\{\sgn w:\ w\ \text{a nonzero dependency}\},
\]
and the Radon partitions are the Radon vectors without zeros. For example, if three of the points lie on a line, the middle one against the outer two, with all other points left out, is a Radon vector. In a generic configuration every split into two groups whose convex hulls intersect is a Radon partition. Indeed, a common point of the hulls gives a dependency with at most one zero. Adding to it a small multiple of a dependency that is nonzero at that entry gives the entry the sign of its group (see the proof of Lemma~\ref{lem:nongeneric}).

\begin{proposition}[depths, special position]\label{prop:general}
Images of $d+2$ points, each of which affinely spans $\R^{d-1}$, have a reconstruction with every point in front of every camera if and only if they share a Radon vector.
\end{proposition}

This contains Theorem~\ref{thm:A}: for generic images a shared Radon vector gives a shared Radon partition (Lemma~\ref{lem:nongeneric}). The two are proved together at the end of this section.

\begin{figure}[ht]
\centering\includegraphics[width=0.58\textwidth]{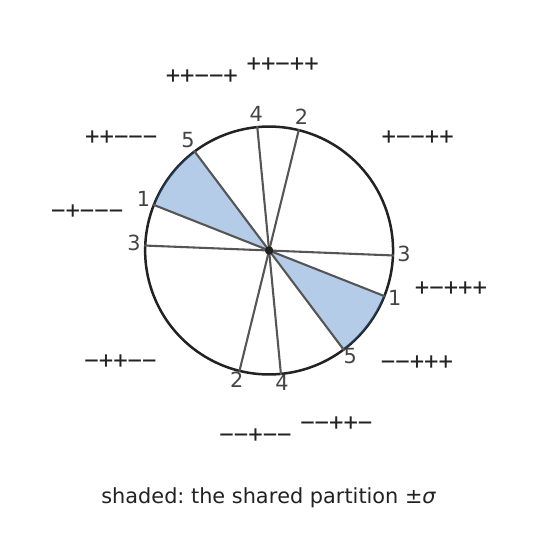}
\caption{The plane $W$ of dependencies of image $u$ of Figure~\ref{fig:four}, with the five lines $w_i=0$, each marked $i$ at both ends. They cut the circle into ten arcs, each carrying a Radon partition of $u$; opposite arcs carry opposite sign vectors. The shaded arcs carry $\pm\sigma$, $\sigma=(+,+,-,-,-)$, the partition shared by the four images of Figure~\ref{fig:four}.}
\label{fig:circle}
\end{figure}

\paragraph{Counting Radon partitions.} For a generic image, $W$ is a plane: the $d+2$ vectors $\tx_i$ span $\R^d$, so their dependencies form a space of dimension $(d+2)-d=2$. Each entry $w_i$ is a linear function on this plane, not identically zero, so it vanishes on a line through the origin, and these $d+2$ lines are different, since no nonzero $w\in W$ has two zero entries. Going once around a circle in $W$ centered at the origin, we cross each line twice, at opposite points, and these $2(d+2)$ points cut the circle into $2(d+2)$ arcs. On each arc no entry vanishes, so the sign vector is constant and is a Radon partition. Opposite arcs have opposite signs, and along half the circle each entry changes sign exactly once. Thus the arcs of a half circle carry different sign vectors, and a generic image has exactly $d+2$ Radon partitions, up to a global sign (Figure~\ref{fig:circle}).

\paragraph{Cameras.} A \emph{camera} is a $d\times(d+1)$ matrix $P=[M\mid m]$ with $\det M\ne0$, taken up to a positive factor \cite{HZ}. It sees $X$ at $x$ when $P\tX=z\,\tx$, and $X$ is \emph{in front} of it when $z>0$.
The \emph{center} of $P$ is the point $C=-M^{-1}m$, where $P(C,1)=0$, and $P$ sends each point $X\ne C$ to the point where the line through $C$ and $X$ meets the image. The \emph{depth} $z$ of $X$ is the last entry of $P\tX$, because the last entry of $\tx$ is $1$. So $z=\pi\cdot X+\pi_0$, where $(\pi,\pi_0)$ is the last row of $P$, is an affine function of $X$. It vanishes on the \emph{principal hyperplane} through $C$, and points with $z<0$ lie behind the camera, where a real pinhole camera cannot see them. For $d=3$ a physical camera is $P=K[R\mid t]$ with $R$ a rotation ($\det R=1$, since a rigid motion of the camera cannot reverse orientation) and $K$ upper triangular with positive diagonal and $K_{33}=1$ (focal lengths, skew, principal point); then $z=r_3\cdot X+t_3$ is the distance from $X$ to the principal plane along the viewing direction $r_3$, the last row of $R$. The camera is \emph{calibrated} if $K$ is known. We work with \emph{uncalibrated} cameras, for which $K$ is unknown, so that $M=KR$ can be any matrix with $\det M>0$.

\paragraph{Handedness.} For every $d$, the sign of $\det M$ is the \emph{handedness} of the camera (well defined, as $P$ is taken up to a positive factor). We call a camera \emph{ordinary} if $\det M>0$, as for every physical camera, and a \emph{mirror camera} if $\det M<0$, as for a physical camera photographing the scene through a mirror. For odd $d$, in particular $d=3$, ``in front and ordinary'' is Hartley's condition $z\det M>0$, which makes sense for $P$ up to any nonzero factor \cite{Hartley98}; for even $d$, $z\det M$ changes sign under $P\mapsto-P$, which is why we fix $P$ up to a positive factor. Reflect the scene by a linear map $H$ with $\det H=-1$: $X_i\mapsto HX_i$, and each camera $P\mapsto P'=P\,\mathrm{diag}(H^{-1},1)$. Since $P'(HX,1)=P\,\mathrm{diag}(H^{-1},1)\,\mathrm{diag}(H,1)(X,1)=P(X,1)$, every image point and every $z$ stay the same, while $M'=MH^{-1}$ has $\det M'=-\det M$. A reflection thus turns mirror cameras into ordinary ones without changing the images or the depths.

\begin{observation}\label{obs:hand}
If every point is in front of every camera and all cameras have the same handedness, the images have a chiral reconstruction.
\end{observation}

\begin{lemma}[dependency preservation]\label{lem:dep}
If a camera sees each scene point $X_i$ at depth $z_i$, then $(z_i\lambda_i)_i\in W$ for every $\lambda\in L$. If all $z_i>0$, this dependency of the image has the same signs as $\lambda$.
\end{lemma}

\begin{proof}
Since $P\tX_i=z_i\tx_i$, applying $P$ to $\sum_i\lambda_i\tX_i=0$ gives $\sum_i(\lambda_iz_i)\tx_i=0$. Positive factors keep signs.
\end{proof}

\begin{lemma}[$\det M$]\label{lem:det}
Fix $k$; in this lemma $i$ runs over the indices $i\ne k$. Let the $X_i$ be affinely independent, $N$ the matrix with columns $\tX_i$ in increasing order, $z_i\ne0$, and $P=[M\mid m]$ the matrix with $P\tX_i=z_i\tx_i$ (it exists and is unique, as the $\tX_i$ form a basis of $\R^{d+1}$). Then
\[
\det M\cdot\det N=(-1)^{d+1}\Bigl(\prod_iz_i\Bigr)\sum_i\frac{C^{(k)}_i}{z_i}.
\]
\end{lemma}

\begin{proof}
Expanding along the last row, $\det\begin{pmatrix}M&m\\0&1\end{pmatrix}=\det M$. Column $i$ of $\begin{pmatrix}M&m\\0&1\end{pmatrix}N$ is
\[
\begin{pmatrix}M&m\\0&1\end{pmatrix}\begin{pmatrix}X_i\\1\end{pmatrix}=\begin{pmatrix}P\tX_i\\1\end{pmatrix}=\begin{pmatrix}z_i\tx_i\\1\end{pmatrix},
\]
so
\[
\det M\cdot\det N=\det\begin{pmatrix}M&m\\0&1\end{pmatrix}\det N=\det\begin{pmatrix}\cdots&z_i\tx_i&\cdots\\\cdots&1&\cdots\end{pmatrix}.
\]
Expanding along the last row turns this determinant into a sum over the entries of $C^{(k)}$: with $p$ the position of $i$ among the indices other than $k$, it is
\[
\sum_i(-1)^{d+1+p}\det(z_j\tx_j)_{j\ne i}=(-1)^{d+1}\Bigl(\prod_jz_j\Bigr)\sum_i\frac{(-1)^p\det(\tx_j)_{j\ne i}}{z_i}=(-1)^{d+1}\Bigl(\prod_jz_j\Bigr)\sum_i\frac{C^{(k)}_i}{z_i}.
\]
\end{proof}

\begin{lemma}[zeros]\label{lem:nongeneric}
If generic images share a Radon vector with a zero entry, they share at least two Radon partitions. So if generic images share exactly one Radon partition, every reconstruction of them with every point in front of every camera has a generic scene.
\end{lemma}

\begin{proof}
Let $w\in W$ have the shared signs, with $w_m=0$; as the image is generic, $m$ is its only zero entry. The $\tx_r$, $r\ne m$, span $\R^d$, so $\tx_m=\sum_{r\ne m}\theta_r\tx_r$ for some $\theta_r$, and
\[
w'=e_m-\sum_{r\ne m}\theta_re_r\in W,\qquad w'_m=1.
\]
For small $\epsilon>0$, $w\pm\epsilon w'\in W$ has the signs of $w$ off $m$ and the sign $\pm$ at $m$. Taking the same sign in every image gives two shared Radon partitions.

For the second claim, suppose the scene is not generic: some $d+1$ of its points, say all but $X_m$, lie on a hyperplane. Then the vectors $\tX_i$, $i\ne m$, are linearly dependent, so some nonzero $\lambda\in L$ has $\lambda_m=0$. By Lemma~\ref{lem:dep}, $\sgn\lambda$ is a Radon vector of every image, with a zero entry, so by the first claim the images share two Radon partitions.
\end{proof}

\begin{proof}[Proof of Theorem~\ref{thm:A} and Proposition~\ref{prop:general}, necessity]
Take a nonzero $\lambda\in L$. By Lemma~\ref{lem:dep}, $(z_i\lambda_i)_i\in W$ has the signs of $\lambda$ in every image, so $\sgn\lambda$ is a shared Radon vector. For generic images, if it has a zero, Lemma~\ref{lem:nongeneric} gives a shared Radon partition.
\end{proof}

\begin{proof}[Proof of Theorem~\ref{thm:A} and Proposition~\ref{prop:general}, sufficiency]
Let the images share a Radon vector $\tau$. Fix $k$ with $\tau_k\ne0$, and for each image a $w\in W$ with $\sgn w=\tau$.

\emph{The scene.} Choose $q$ with $\sgn q=\tau$ and $\sum_iq_i=0$ (to be adjusted below), $X_i$, $i\ne k$, affinely independent, and
\[
X_k=-\frac1{q_k}\sum_{i\ne k}q_iX_i,\qquad\text{so that}\qquad \sum_iq_i\tX_i=0.
\]

\emph{The camera for one image.} Put $z_i=w_i/q_i$ where $\tau_i\ne0$, and choose any $z_i>0$ where $\tau_i=0$; in both cases $q_iz_i=w_i$. Let $P$ be the matrix with $P\tX_i=z_i\tx_i$ for $i\ne k$ (Lemma~\ref{lem:det}). Then
\[
P\tX_k=-\frac1{q_k}\sum_{i\ne k}q_iz_i\tx_i=-\frac1{q_k}\sum_{i\ne k}w_i\tx_i=\frac{w_k}{q_k}\,\tx_k,\qquad \frac{w_k}{q_k}>0,
\]
so $P$ sees every point at the right place and in front.

\emph{$\det M\ne0$.} By Lemma~\ref{lem:det} we need
\[
\Delta=\sum_{i\ne k}\frac{C^{(k)}_i}{z_i}\ne0.
\]
The vector $C^{(k)}$ is nonzero, since otherwise the $\tx_i$, $i\ne k$, lie in a hyperplane, and so does $\tx_k=-\frac1{w_k}\sum_{i\ne k}w_i\tx_i$, contrary to the hypothesis that the image affinely spans $\R^{d-1}$.

If $C^{(k)}_i\ne0$ for some $i$ with $\tau_i=0$, then $\Delta\ne0$ for all but at most one value of that $z_i$. Otherwise
\[
\Delta=\sum_{i\ne k,\ \tau_i\ne0}\frac{C^{(k)}_i}{w_i}\,q_i,
\]
a nonzero linear form in these $q_i$. They range over an open set, since they can be perturbed freely ($q_k$ absorbs the change), and a nonzero linear form vanishes only on a hyperplane, which contains no open set. Choose $q$ off these hyperplanes, one for each image, and then the free depths.
\end{proof}

\section{All cameras for one image}\label{sec:one}

Fix a Radon partition $\sigma$ shared by all images. We look for generic scenes with Radon partition $\sigma$. For existence (Theorem~\ref{thm:B}) any shared $\sigma$ will do. For non-existence (Theorem~\ref{thm:C}) $\sigma$ will be the only shared partition, and then, by Lemma~\ref{lem:nongeneric}, every reconstruction with all points in front has such a scene.

\paragraph{The scene.} For a generic scene with Radon partition $\sigma$, the line $L$ contains a vector $q$ with $\sgn q=\sigma$, unique up to a positive factor. We call $q$ the \emph{Radon coefficients} of the scene. They lie in the open cone
\[
Q=\Bigl\{q\in\R^{d+2}:\ \sgn q=\sigma,\ \textstyle\sum_iq_i=0\Bigr\},
\]
and every $q\in Q$ occurs: choose $X_1,\dots,X_{d+1}$ affinely independent and put
\[
X_{d+2}=-\frac1{q_{d+2}}\sum_{i\le d+1}q_iX_i .
\]
Two generic scenes with the same Radon coefficients differ by an affine map, $\tX\mapsto T\tX$ with $T=\begin{pmatrix}H&*\\0&1\end{pmatrix}$ (the one taking $X_1,\dots,X_{d+1}$ to $X'_1,\dots,X'_{d+1}$; the formula for $X_{d+2}$ does the rest). As for the reflection in Section~\ref{sec:depths}, such a map keeps every image point and every depth:
\[
P'=PT^{-1},\qquad P'T\tX=P\tX,\qquad M'=MH^{-1}.
\]
Only $q$, up to a positive factor, therefore matters. Since $q\in L$ and $L$ is spanned by the scene's Cramer dependency $\Lambda$ (Section~\ref{sec:depths}), we can write
\[
q=\mu\Lambda,\qquad \varepsilon=(-1)^{d+1}\sgn\mu,
\]
where the sign $\varepsilon$ depends only on the scene.

\begin{figure}[ht]
\centering\includegraphics[width=0.95\textwidth]{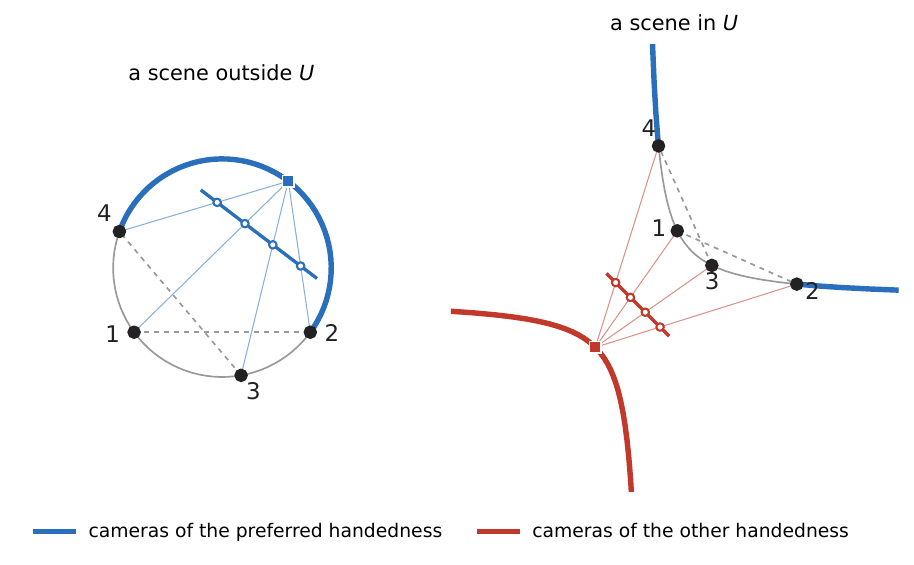}
\caption{The cameras that produce one image, for two scenes, when $d=2$: four points in the plane, seen by cameras whose image is a line. The image is $u_1=(2,0,1,3)$ of Figure~\ref{fig:line}, with $\sigma=(+,+,-,-)$ (the segments $12$ and $34$ cross) and ends $k=2$, $l=4$. Along the family the center of the camera runs from point $2$ to point $4$ on a conic through the four points (Remark~\ref{rem:rnc}). A square marks one camera, drawn with its rays to the points and its image line. Left: the conic is an ellipse, and all cameras have the preferred handedness. Right: the conic is a hyperbola; the center leaves to infinity, runs along the other branch, where the cameras have the other handedness, and returns. Each scene is drawn in affine coordinates in which the conic is a circle or a rectangular hyperbola.}
\label{fig:family}
\end{figure}

\begin{figure}[ht]
\centering\includegraphics[width=0.92\textwidth]{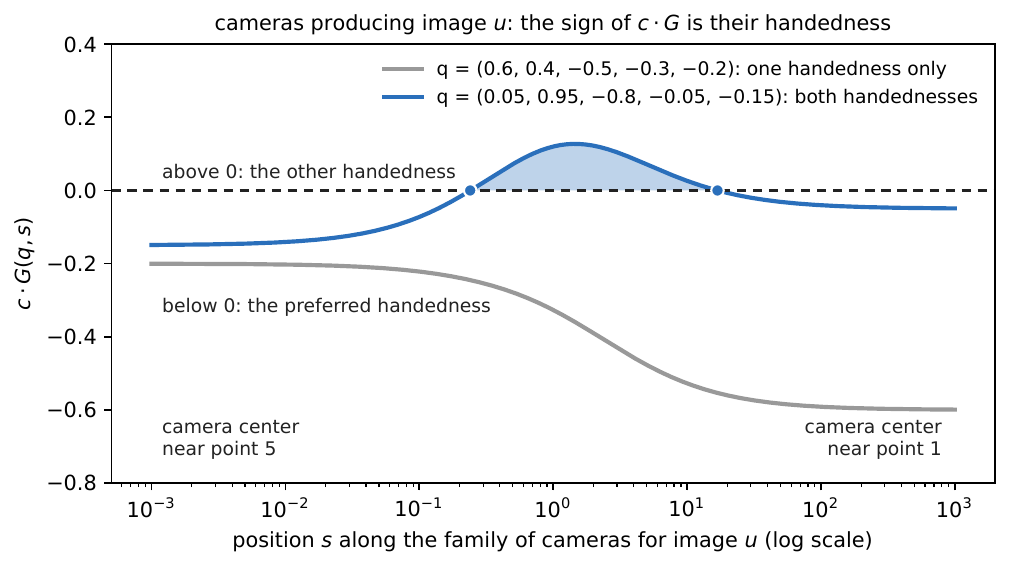}
\caption{The cameras that produce image $u$ of Figure~\ref{fig:four} ($l=1$, $k=5$), for two scenes $q$. The grey curve stays below zero, so all its cameras have the preferred handedness. The blue curve crosses zero twice (dots), and the cameras in the shaded range have the other handedness. Near both ends of the family the handedness is the preferred one.}
\label{fig:hand}
\end{figure}

\paragraph{The picture.} Fix the scene and one image. A dimension count suggests that the cameras that produce this image with every point in front form a one-parameter family: a camera has $d(d+1)-1$ degrees of freedom, the $d+2$ image points impose $(d+2)(d-1)$ conditions, and the difference is one. We describe this family explicitly below. Along the family the center of the camera, its pinhole, moves from one scene point $X_k$ to another, $X_l$. The family ends where a depth reaches zero, and since the image point stays fixed, this happens exactly when the pinhole reaches that point. Near the two ends the handedness of the camera is forced by the image; whether it changes in between depends on the scene (Figures~\ref{fig:family} and~\ref{fig:hand}).

\paragraph{The cameras for one image.} Fix an image, with dependency plane $W$. Its \emph{$\sigma$-sector} is
\[
S=\{w\in W:\ \sgn w=\sigma\}.
\]
It is an open angle in the plane $W$, of less than $180^\circ$, since $w\in S$ implies $-w\notin S$. Each of its two boundary rays consists of vectors with exactly one zero entry (Section~\ref{sec:depths}), at points $k\ne l$ (if both were at $k$, then $W\subseteq\{w_k=0\}$). So
\[
S=\{t(A+sB):\ s,t>0\},
\]
where $A$ and $B$, fixed up to positive factors, span its two edges: $A$ vanishes at the point $k$ and $B$ at the point $l$, and all their other entries have the signs of $\sigma$. We call $k$ and $l$ the \emph{ends} of $\sigma$ in the image. Since $A$ and the Cramer dependency $C^{(k)}$ both span the line $\{w\in W:\ w_k=0\}$,
\[
C^{(k)}=\alpha A,\qquad \alpha\ne0.
\]

Each $w\in S$ determines a matrix $P_w$, a camera unless its $\det M$ vanishes, and every camera that sees all the scene points in front arises in this way. Indeed, if $P$ sees every $X_i$ at $x_i$ with depth $z_i>0$, then $(q_iz_i)_i\in S$ by Lemma~\ref{lem:dep}. Conversely, for $w\in S$ let
\[
z_i=\frac{w_i}{q_i}>0,\qquad P_w\tX_i=z_i\tx_i\quad(i\ne k),
\]
as in Lemma~\ref{lem:det}; as in the proof of Theorem~\ref{thm:A}, also $P_w\tX_k=z_k\tx_k$. Since $P_{tw}=tP_w$, the cameras that produce the image with every point in front are, up to a positive factor, the matrices
\[
P_s=P_{A+sB}=[M_s\mid m_s],\qquad s>0,\qquad \det M_s\ne0 .
\]
Nothing restricts $M_s$ beyond this, which is why these cameras are uncalibrated. At the ends of the family, $z_k=sB_k/q_k\to0$ as $s\to0$, and the camera center tends to $X_k$; likewise, dividing by $s$, the center tends to $X_l$ as $s\to\infty$. So $s$ is the position of the camera along the family. Its handedness is $\varepsilon c$ times the sign of a single function $G(q,s)$ (Lemma~\ref{lem:hand}), so the camera switches handedness exactly where $G$ changes sign.

The table collects the notation and what each object depends on.
\begin{center}\small
\begin{tabular}{l|l|l}
symbol & meaning & depends on\\\hline
$\sigma$ & shared Radon partition & all images\\
$q=\mu\Lambda$, $\varepsilon$ & Radon coefficients; $\varepsilon=(-1)^{d+1}\sgn\mu$ & the scene\\
$A$, $B$, $k$, $l$ & edges of the $\sigma$-sector, the ends & the plane $W$\\
$\rho_i$, $G$ & $\rho_i=B_i/A_i$; see Lemma~\ref{lem:hand} & $W$; $G$ also on $q$, $s$\\
$\alpha$, $c$ & $C^{(k)}=\alpha A$; $c=(-1)^k\sigma_k\sgn\alpha$ & the image, with its chirotope
\end{tabular}
\end{center}

\begin{lemma}[handedness]\label{lem:hand}
Let
\[
\rho_i=\frac{B_i}{A_i}\ \ (i\ne k),\qquad G(q,s)=\sum_{i\ne k}\frac{q_i}{1+s\rho_i},\qquad c=(-1)^k\sigma_k\sgn\alpha.
\]
Then $\rho_l=0<\rho_i$ for $i\ne k,l$, and
\[
\sgn\det M_s=\varepsilon\,c\,\sgn G(q,s),\qquad G(q,0)=-q_k,\qquad \lim_{s\to\infty}G(q,s)=q_l .
\]
In particular $\det M_s\ne0$ for all but finitely many $s$.
\end{lemma}

\begin{proof}
$\rho_l=0$ as $B_l=0$, and $\rho_i>0$ for $i\ne k,l$ as $A_i$ and $B_i$ both have the sign $\sigma_i$. In Lemma~\ref{lem:det}, $z_i=A_i(1+s\rho_i)/q_i$ and $C^{(k)}_i=\alpha A_i$, so
\[
\sum_{i\ne k}\frac{C^{(k)}_i}{z_i}=\alpha\,G(q,s),\qquad \det N=(-1)^k\Lambda_k=(-1)^k\frac{q_k}{\mu}.
\]
As $\prod_iz_i>0$, Lemma~\ref{lem:det} gives
\[
\sgn\det M_s=(-1)^{d+1}\sgn\alpha\,\sgn G(q,s)\cdot(-1)^k\sigma_k\sgn\mu=\varepsilon\,c\,\sgn G(q,s).
\]
Next, $G(q,0)=\sum_{i\ne k}q_i=-q_k$, and as $s\to\infty$ every term with $\rho_i>0$ tends to $0$, leaving $q_l$. Since $G(q,s)\prod_{i\ne k}(1+s\rho_i)$ is a polynomial in $s$ with value $-q_k\ne0$ at $s=0$, it has finitely many zeros.
\end{proof}

The $\rho_i$ are distinct: if $\rho_i=\rho_j$ with $i\ne j$, then $B_iA-A_iB\in W$ is nonzero and vanishes at $i$ and at $j$, but in a generic image no nonzero dependency has two zero entries (Section~\ref{sec:depths}). Listing the points by increasing $\rho$, with $\rho_k=\infty$, gives the \emph{$\rho$-order} of the image:
\[
l=a_1,\ a_2,\ \dots,\ a_{d+2}=k,\qquad 0=\rho_{a_1}<\rho_{a_2}<\dots<\rho_{a_{d+1}}.
\]

\begin{remark}[where the cameras are]\label{rem:rnc}
The center of $P_s$ spans its kernel, so its homogeneous coordinates are the signed $d\times d$ minors of $P_s$. These are polynomials of degree at most $d$ in $s$.\par As $s$ runs through $\R\cup\{\infty\}$ the center traces a rational curve (a conic for $d=2$, a twisted cubic for $d=3$) through $X_k$ ($s=0$), $X_l$ ($s=\infty$) and every other $X_i$ ($s=-1/\rho_i$, where $z_i=0$); the cameras of the image form its arc with $s>0$. The last coordinate is $\pm\det M_s$, so the handedness changes exactly where the center crosses the hyperplane at infinity; in Figure~\ref{fig:hand} the blue family does so twice.
\end{remark}

Reflecting the scene flips $\varepsilon$ and every handedness (Section~\ref{sec:depths}), so only handedness relative to $\varepsilon$ matters. The \emph{relative handedness} of $P_s$ is
\[
\eta(s)=\varepsilon\sgn\det M_s=c\,\sgn G(q,s),\qquad \eta(0^+)=-c\,\sigma_k,\qquad \eta(\infty)=c\,\sigma_l ,
\]
where $\eta(0^+)$ and $\eta(\infty)$ are its values near the two ends.

\begin{corollary}[reduction]\label{cor:reduction}
The images have a chiral reconstruction with a generic scene whose Radon partition is $\sigma$ if and only if there are $q\in Q$ and, for each image $j$, a parameter $s_j>0$ such that
\[
c_j\,G_j(q,s_j),\quad j=1,2,\dots,
\]
are all nonzero and of the same sign. If $\sigma$ is the only Radon partition the images share, every chiral reconstruction is of this kind.
\end{corollary}

\begin{proof}
The cameras with every point in front are the $P_{s_j}$, of relative handedness $c_j\sgn G_j(q,s_j)$. By Observation~\ref{obs:hand}, a chiral reconstruction exists if and only if these can be chosen all equal and nonzero. The last sentence is Lemma~\ref{lem:nongeneric}.
\end{proof}

\section{Handedness: two and three views}\label{sec:three}

\begin{lemma}[one- and two-handed images]\label{lem:kinds}
\begin{enumerate}
\item[(i)] If $\sigma_k=\sigma_l$, then $\eta(0^+)=-\eta(\infty)$ for every $q\in Q$: the image is produced by cameras of both handednesses. Call the image \emph{two-handed}.
\item[(ii)] If $\sigma_k=-\sigma_l$, then $\eta(0^+)=\eta(\infty)=e$ for every $q\in Q$, where
\[
e=c\,\sigma_l .
\]
We call the image \emph{one-handed}, with \emph{preferred handedness} $e$. Its \emph{exceptional set} $U$ consists of the scenes for which cameras of the opposite handedness $-e$ also exist:
\[
U=\{q\in Q:\ \sigma_l\,G(q,s)<0\ \text{for some }s>0\}.
\]
It is open and nonempty.
\end{enumerate}
\end{lemma}

\begin{proof}
(i) and the first claim of (ii) follow from $\eta(0^+)=-c\sigma_k$ and $\eta(\infty)=c\sigma_l$. In (ii), $c=e\sigma_l$ gives $\eta(s)=e\,\sgn\bigl(\sigma_lG(q,s)\bigr)$, so $\eta(s)=-e$ exactly when $\sigma_lG(q,s)<0$; this is the formula for $U$, which is open as $G$ is continuous. For nonemptiness, fix $s_0>0$ and take $q^0=A+s_0B\in S\subseteq Q$, the image's own dependency. Then
\[
\frac{q^0_i}{1+s_0\rho_i}=A_i\quad(i\ne k),\qquad\text{so}\qquad G(q^0,s_0)=\sum_iA_i=0 .
\]
The linear function $q\mapsto G(q,s_0)$ has coefficient $1$ at $l$ and $0$ at $k$, so it is not constant on the hyperplane $\sum_iq_i=0$. Moving $q^0$ slightly within $Q$ therefore gives $G(q,s_0)$ either sign.
\end{proof}

Neither $e$ nor $U$ depends on which end is called $k$, since both are defined by handedness. $U$ depends only on the plane $W$, and $e$ also on the chirotope. For the mirror image $(Fx_i)$, with $F$ a reflection of $\R^{d-1}$, the map $\tx\mapsto\mathrm{diag}(F,1)\tx$ has determinant $-1$. So the mirror image has the same $W$, hence the same Radon partitions, ends, $\rho$-order and set $U$, but the opposite chirotope, and $\alpha$, $c$ and $e$ change sign.

\begin{remark}[shape of $U$]\label{rem:U}
The complement
\[
Q\setminus U=\{q\in Q:\ \sigma_lG(q,s)\ge0\ \text{for all }s>0\}
\]
is an intersection of half-spaces, hence a convex cone. But $U$ need not be convex, which is why Helly's theorem does not apply to the intersections in Proposition~\ref{prop:criterion} (Section~\ref{sec:questions}). For $d=2$, write the $\rho$-order as $l,a,b,k$; then $\sigma_a=\sigma_k=-\sigma_l$ and $\sigma_b=\sigma_l$ (Lemma~\ref{lem:realize}(ii)). Expanding,
\[
\sigma_lG(q,s)(1+s\rho_a)(1+s\rho_b)=\beta_2s^2+\beta_1s+\beta_0,
\]
\[
\beta_0=-\sigma_lq_k>0,\qquad \beta_1=\sigma_l\bigl(\rho_bq_l-\rho_aq_k+(\rho_b-\rho_a)q_a\bigr),\qquad \beta_2=\sigma_l\rho_a\rho_b\,q_l>0,
\]
after eliminating $q_b=-q_l-q_a-q_k$. A quadratic with $\beta_0,\beta_2>0$ is negative for some $s>0$ exactly when $\beta_1<-2\sqrt{\beta_0\beta_2}$, so
\[
U=\bigl\{q\in Q:\ \beta_1<-2\sqrt{\beta_0\beta_2}\bigr\}.
\]
The map $q\mapsto\beta$ is linear, with inverse
\[
\begin{aligned}
\sigma_lq_l&=\frac{\beta_2}{\rho_a\rho_b}, & (\rho_b-\rho_a)\,\sigma_lq_a&=\beta_1-\frac{\beta_2}{\rho_a}-\rho_a\beta_0,\\
\sigma_lq_k&=-\beta_0, & (\rho_b-\rho_a)\,\sigma_lq_b&=\rho_b\beta_0-\beta_1+\frac{\beta_2}{\rho_b},
\end{aligned}
\]
so every $\beta$ with $\beta_0,\beta_2>0>\beta_1$ comes from a point of $Q$. The points of $Q$ with $\beta=(1,-7,9)$ and $\beta=(9,-7,1)$ lie in $U$, but their midpoint, with $\beta=(5,-7,5)$, does not. Since these three values of $\beta$ occur for every one-handed image with $d=2$, no exceptional set is convex when $d=2$.
\end{remark}

For $h\in\{+,-\}$ let
\[
I(h)=\{j:\ \text{image $j$ is one-handed with preferred handedness }-h\}.
\]
Every image $j\notin I(h)$ has, for every $q\in Q$, cameras of relative handedness $h$ near an end of its family. Corollary~\ref{cor:reduction} becomes:

\begin{proposition}[criterion]\label{prop:criterion}
Generic images sharing exactly one Radon partition have a chiral reconstruction if and only if, for some $h\in\{+,-\}$,
\[
\bigcap_{j\in I(h)}U_j\ne\emptyset
\]
(an empty intersection being $Q$).
\end{proposition}

\begin{proof}
Suppose first that the intersection is nonempty, and choose $q$ in it. For each image in $I(h)$ choose a camera of handedness $h$, which exists as $q\in U_j$; for every other image choose a camera near an end of its family, which also has handedness $h$. Corollary~\ref{cor:reduction} gives a chiral reconstruction. Conversely, a chiral reconstruction has a generic scene $q$ (Lemma~\ref{lem:nongeneric}) and, by Corollary~\ref{cor:reduction}, cameras of one relative handedness $h$; each image in $I(h)$ then has a camera of the handedness it does not prefer, so $q\in U_j$ for all $j\in I(h)$.
\end{proof}

\begin{proof}[Proof of Theorem~\ref{thm:B}]
Necessity is Theorem~\ref{thm:A}. Conversely, let the images share $\sigma$. Since each image lies in at most one of $I(+)$ and $I(-)$,
\[
|I(+)|+|I(-)|\le3,
\]
some $h$ has $|I(h)|\le1$, and then $\bigcap_{j\in I(h)}U_j$ is $Q$ or a single nonempty $U_{j_0}$. The first half of the proof of Proposition~\ref{prop:criterion}, which does not use that $\sigma$ is the only shared partition, gives a chiral reconstruction.
\end{proof}

The proof gives more: any number of generic images sharing $\sigma$ have a chiral reconstruction if, for some $h$, at most one of them is one-handed with preferred handedness $-h$; for instance, if all the one-handed images prefer the same handedness.

For two images the shared Radon partition can be tested by determinants. For $d=3$ the test below is that of Pryhuber, Sinn and Thomas \cite[Corollary~6.5]{PST}, so together with Theorem~\ref{thm:B} it reproves their two-view criterion.

\begin{proposition}[determinant test]\label{prop:det}
For $i\ne j$ let $Z=\{1,\dots,d+2\}\setminus\{i,j\}$ and, for $m\in Z$,
\[
\pi_m=\det(\tilde u_{Z\setminus m},\tilde u_i)\,\det(\tilde v_{Z\setminus m},\tilde v_j),
\]
where $\tilde u_{Z\setminus m}$ stands for the columns $\tilde u_r$, $r\in Z\setminus\{m\}$, in increasing order. Two generic images $u,v$ of $d+2$ points share a Radon partition if and only if, for some $i\ne j$, the $d$ numbers $\pi_m$, $m\in Z$, all have the same sign.
\end{proposition}

\begin{proof}
Let $W_u$ and $W_v$ be the dependency planes of $u$ and $v$, and $D\in W_u$, $E\in W_v$ the dependencies with $D_j=0$ and $E_i=0$; each is unique up to a factor and has no other zero. By Cramer's rule, listing $Z$ in increasing order followed by $i$ (respectively $j$), with $p(m)$ the position of $m$ in $Z$,
\[
D_m=(-1)^{p(m)}\det(\tilde u_{Z\setminus m},\tilde u_i),\qquad E_m=(-1)^{p(m)}\det(\tilde v_{Z\setminus m},\tilde v_j)\qquad(m\in Z),
\]
so $\pi_m=D_mE_m$. The condition says that $\sgn D=\pm\sgn E$ on $Z$.

If so, scale $E$ so that $\sgn D=\sgn E$ on $Z$, and let $\sigma=\sgn D$ off $j$ and $\sigma_j=\sgn E_j$. As in the proof of Lemma~\ref{lem:nongeneric}, $D\pm\epsilon w'$ gives either sign at $j$, so $\sigma$ is a Radon partition of $u$; likewise of $v$. Conversely, let $\sigma$ be shared, and let the ends of $\sigma$ be $k\ne l$ in $u$ and $k'\ne l'$ in $v$. Choose
\[
j\in\{k,l\},\qquad i\in\{k',l'\},\qquad i\ne j .
\]
Then $D$ and $E$ are multiples of edges of the two $\sigma$-sectors, so $\sgn D=\pm\sigma=\pm\sgn E$ on $Z$.
\end{proof}

A second test uses two auxiliary vectors, which turn out to be the epipoles of a reconstruction. For five points ($d=3$) it is Werner's combinatorial condition \cite[\S8]{Werner03b}, which he found equivalent to two-view feasibility by enumerating cases.

\begin{proposition}[Werner's condition]\label{prop:werner}
Two generic images $u,v$ of $d+2$ points share a Radon partition if and only if there are $f,f'\in\R^d$ with
\[
\sgn\det(\tilde u_T,f)=-\sgn\det(\tilde v_T,f')\ne0\qquad\text{for all $(d-1)$-sets }T\subset\{1,\dots,d+2\},
\]
where $\tilde u_T$ stands for the columns $\tilde u_a$, $a\in T$, in increasing order.
\end{proposition}

Replacing $f'$ by $-f'$ shows that the sign in this condition may equally be $+$; only the agreement up to one global sign matters. For $d=2$ the condition always holds (take $f=(t,1)$ and $f'=-(t',1)$, with $t$ to the left of the points of $u$ and $t'$ to the left of those of $v$). So any two generic images of four points on a line share a Radon partition and, by Theorem~\ref{thm:B}, have a chiral reconstruction.

\begin{figure}[ht]
\centering\includegraphics[width=0.7\textwidth]{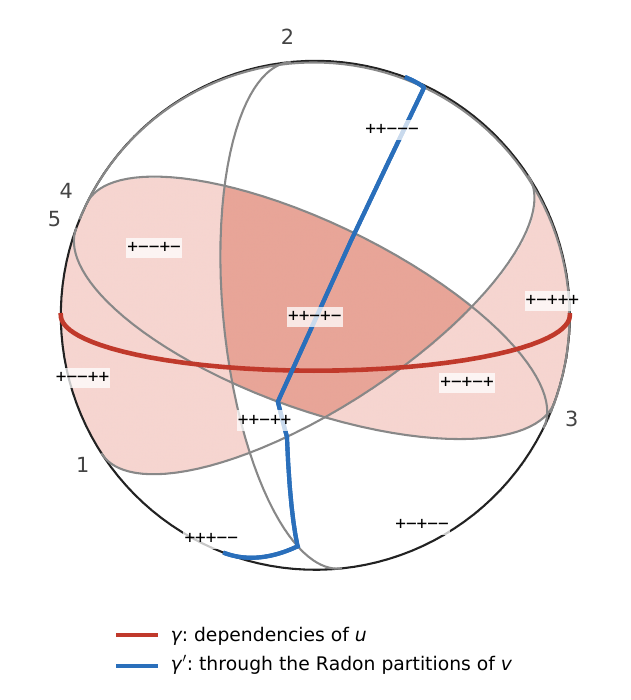}
\caption{The proof of Proposition~\ref{prop:werner} for $d=3$, for two images $u,v$ of five points that share one Radon partition. The unit sphere of $V$ (the upper hemisphere seen from above; antipodal points of the rim are identified) is cut by the five planes $w_a=0$, each marked $a$, into regions, each with one sign vector, shown up to a global sign. The great circle $\gamma$ of $W_u$ passes through the Radon partitions of $u$ (shaded), and the curve $\gamma'$ through those of $v$. Both curves are antipodally symmetric, so they cannot avoid each other; they meet in the shared Radon partition (dark).}
\label{fig:werner}
\end{figure}

\begin{proof}
The first half of the proof draws the two dependency planes as closed curves on one sphere; each curve is symmetric under the antipodal map, and two such curves cannot avoid each other (Figure~\ref{fig:werner}). The second half takes for $f,f'$ the epipoles of a chiral reconstruction.

\emph{From $f,f'$ to a shared partition.} Suppose $f,f'$ exist. Let $W_u$ and $W_v$ be the dependency planes of $u$ and $v$, let $V=\{w\in\R^{d+2}:\sum_aw_a\tilde u_a\in\R f\}\supseteq W_u$, and $V'\supseteq W_v$ likewise. These are the dependency spaces of the images $\check u_a,\check v_a$ of the vectors $\tilde u_a,\tilde v_a$ in $\R^d/\R f$ and $\R^d/\R f'$, and $\det(\check u_T)=\pm\det(\tilde u_T,f)$, with a sign that does not depend on $T$. So the hypothesis says that every $d-1$ of the $\check u_a$ are independent, and that the $\check u_a$ and the $\check v_a$ have chirotopes that agree up to a global sign, hence the same oriented matroid: $V$ and $V'$ have the same sign vectors \cite{OMbook}. In particular $V$ has dimension $(d+2)-(d-1)=3$, and none of its nonzero vectors has three zero entries. Hence the planes $w_a=0$ cut the unit sphere of $V$ into cells (regions, arcs and vertices), each the set of unit vectors with one sign vector, and likewise for $V'$. The two cell complexes have the same cells, ordered in the same way, so there is a homeomorphism $\psi$ between the spheres taking each cell to the cell with the same sign vector \cite{OMbook}; as antipodal cells have opposite sign vectors, $\psi$ takes antipodal cells to antipodal cells.

Now compare the great circle $\gamma$ of $W_u$ with $\gamma'=\psi^{-1}(\text{great circle of }W_v)$ (Figure~\ref{fig:werner}). The regions met by $\gamma$ carry the Radon partitions of $u$, those met by $\gamma'$ those of $v$, and $\gamma'$, like $\gamma$, meets a region $\mathcal T$ exactly when it meets $-\mathcal T$. Suppose no region meets both. As $u$ is generic, $\gamma$ avoids the vertices and crosses every arc it meets, so the closed regions met by $\gamma'$ avoid $\gamma$. These closed regions cover $\gamma'$ (the great circle of $W_v$ lies in no plane $w_a=0$), so the connected curve $\gamma'$ lies in one of the two open hemispheres $\Omega,-\Omega$ bounded by $\gamma$, say $\Omega$. But if $\gamma'$ meets $\mathcal T\subseteq\Omega$, it also meets $-\mathcal T\subseteq-\Omega$, a contradiction.

\emph{From a shared partition to $f,f'$.} Conversely, let $u$ and $v$ share $\sigma$. In the notation of Section~\ref{sec:one}, write $P_1(s)$ and $P_2(s)$ for the matrices $P_s$ of $u$ and of $v$. By the proof of Theorem~\ref{thm:B} there are a scene $q\in Q$ and $s_1,s_2>0$ for which the cameras $P_1=P_1(s_1)$ and $P_2=P_2(s_2)$ have the same handedness, and for this $q$ such pairs $(s_1,s_2)$ form a nonempty open set $O$ (Lemma~\ref{lem:hand}). For a pair in $O$ let $C_1,C_2$ be the centers of the two cameras, and take the epipoles $f=P_1\tilde C_2$, $f'=P_2\tilde C_1$. Since $P\tilde Y=M(Y-C)$ for a camera with center $C$, for every $(d-1)$-set $T$
\[
\Bigl(\prod_{a\in T}z_a\Bigr)\det(\tilde u_T,f)=\det M_1\,\det(\tilde X_T,\tilde C_2,\tilde C_1)=-\frac{\det M_1}{\det M_2}\Bigl(\prod_{a\in T}z'_a\Bigr)\det(\tilde v_T,f'),
\]
where $z_a,z'_a>0$ are the depths in the two cameras. Thus $f,f'$ satisfy the condition if $\det(\tilde X_T,\tilde C_2,\tilde C_1)\ne0$ for every $T$, and it remains to find such a pair in $O$.

Let $\hat C_j(s)$ be the vector of signed $d\times d$ minors of $P_j(s)$, for any real $s$. Its entries are polynomials in $s$, it spans the kernel of $P_j(s)$ when the rank is $d$, and it is a multiple of $\tilde C_j$ when $P_j(s)$ is a camera. For every point $i$ other than the end $l$ of image $j$, the depth $z_i$ vanishes at some real $s$: at $s=0$ for the end $k$, and at $s=-1/\rho_i$ otherwise. There $P_j(s)$ sends $\tilde X_i$ to $0$ and the other $\tilde X_r$ to nonzero multiples of the image points, any $d$ of which span $\R^d$; so it has rank $d$, and $\hat C_j(s)$ is a nonzero multiple of $\tilde X_i$.

Now fix $T$. The determinant
\[
D_T(s_1,s_2)=\det\bigl(\tilde X_T,\hat C_2(s_2),\hat C_1(s_1)\bigr)
\]
is a polynomial in $s_1,s_2$. The set $T$ misses three points. Choose among them a point $i_1$ that is not the end $l$ of $u$ and then, among the other two, a point $i_2$ that is not the end $l$ of $v$. At the parameters where $\hat C_2$ and $\hat C_1$ are multiples of $\tilde X_{i_2}$ and $\tilde X_{i_1}$, $D_T$ is a nonzero multiple of $\det(\tilde X_T,\tilde X_{i_2},\tilde X_{i_1})$, which is not zero, as any $d+1$ points of a generic scene are affinely independent. So no $D_T$ vanishes identically. The zero set of a nonzero polynomial has empty interior, so the open set $O$ contains a pair at which no $D_T$ vanishes. For this pair $\det(\tilde X_T,\tilde C_2,\tilde C_1)\ne0$ for every $T$.
\end{proof}

\section{Four views}\label{sec:four}

With four images, each of $I(+)$ and $I(-)$ can have two members, and a chiral reconstruction then needs, for some $h$, the two exceptional sets in $I(h)$ to intersect. These sets can be disjoint.

\begin{proposition}[partial-sum obstruction]\label{prop:partial}
For a one-handed image with $\rho$-order $l=a_1,\dots,a_{d+2}=k$, let $T_m=q_{a_1}+\dots+q_{a_m}$. Then
\[
G(q,s)=\sum_{m=1}^{d+1}T_m\bigl(\varphi_m(s)-\varphi_{m+1}(s)\bigr),\qquad \varphi_m(s)=\frac{1}{1+s\rho_{a_m}},\ \varphi_{d+2}=0,
\]
with positive weights $\varphi_m-\varphi_{m+1}$. The outer sums $T_1=q_l$ and $T_{d+1}=-q_k$ have the sign $\sigma_l$. Hence for $q\in U$ some partial sum $T_m$ has the sign $-\sigma_l$.
\end{proposition}

\begin{proof}
With $T_0=0$, summation by parts gives
\[
G(q,s)=\sum_{m=1}^{d+1}(T_m-T_{m-1})\varphi_m=\sum_{m=1}^{d+1}T_m(\varphi_m-\varphi_{m+1}),
\]
and $\varphi_1>\varphi_2>\dots>\varphi_{d+1}>\varphi_{d+2}=0$ as the $\rho_{a_m}$ increase. The image is one-handed, so $\sigma_k=-\sigma_l$ and $T_{d+1}=-q_k$ has the sign $\sigma_l$. If no $T_m$ had the sign $-\sigma_l$, then $\sigma_lG(q,s)>0$ for all $s>0$, since the $T_1$ term is nonzero, and $q\notin U$.
\end{proof}

In probabilistic terms, normalize the entries of $q$ of sign $\sigma_l$, and those of sign $-\sigma_l$, to probability distributions on the $\rho$-order. No $T_m$ has the sign $-\sigma_l$ exactly when the first distribution puts at least as much mass as the second on every initial segment of the list (first-order stochastic dominance). Then the decreasing functions $1/(1+s\rho)$ have a larger mean under the first distribution, so $q\notin U$.

The converse need not hold: the exceptional set tests only the particular functions $1/(1+s\rho)$, not all decreasing functions. Proposition~\ref{prop:notchiro} exploits this.

\begin{remark}[how often the handedness switches]\label{rem:tp}
A kernel $K(y,\rho)$ is \emph{strictly totally positive} if $\det\bigl[K(y_i,\rho_j)\bigr]_{i,j\le n}>0$ whenever $y_1<\dots<y_n$ and $\rho_1<\dots<\rho_n$. Such a kernel is \emph{variation diminishing} \cite{Karlin}: for $\rho_1<\dots<\rho_n$, the function $y\mapsto\sum_jq_jK(y,\rho_j)$ changes sign at most as often as the sequence $q_1,\dots,q_n$. With $y=1/s$,
\[
G(q,s)=y\sum_{i\ne k}\frac{q_i}{y+\rho_i},
\]
and the Cauchy kernel $K(y,\rho)=1/(y+\rho)$ is strictly totally positive for $y>0$, $\rho\ge0$, since
\[
\det\Bigl[\frac1{y_i+\rho_j}\Bigr]=\frac{\prod_{i<j}(y_j-y_i)(\rho_j-\rho_i)}{\prod_{i,j}(y_i+\rho_j)}>0 .
\]
The camera $P_s$ switches handedness exactly where $G(q,s)$ changes sign (Lemma~\ref{lem:hand}), so it switches at most as often as the sequence $q_{a_1},\dots,q_{a_{d+1}}$ changes sign, that is, as often as $\sigma$ does along $a_1,\dots,a_{d+1}$. For a one-handed image the number of switches is also even, as $\eta(0^+)=\eta(\infty)$; for the images in the proof of Theorem~\ref{thm:C} it is at most $2$, as in Figure~\ref{fig:hand}.
\end{remark}

Our examples for Theorem~\ref{thm:C} rest on one pattern of $\rho$-orders.

\begin{proposition}[two orders that exclude each other]\label{prop:orders}
Let $\sigma$ have exactly two entries $+$, at $p$ and $p'$, and let $S_u\subseteq S_v$ be sets of points with $\sigma_i=-$. Let $u$ and $v$ be one-handed images whose $\rho$-orders, for a suitable labeling of the ends, read
\[
u:\ p',\ S_u,\ p,\ \dots\qquad\qquad v:\ S_v,\ p',\ \dots,\ p,
\]
each set in some order. Then the exceptional sets of $u$ and $v$ are disjoint.
\end{proposition}

\begin{proof}
In $u$, $q_{p'}$ comes first, so a partial sum becomes negative only if the points of $S_u$ outweigh it: $U_u$ bounds $q_{p'}$ from above. In $v$, the partial sums are negative until $q_{p'}$ is added, so one becomes positive only if $q_{p'}$ outweighs the points of $S_v$: $U_v$ bounds $q_{p'}$ from below. Write $T^u_m$ and $T^v_m$ for the partial sums of the two images, and $n_u=|S_u|$, $n_v=|S_v|$. In $u$, $l=p'$ and $\sigma_l=+$. The entries after $p'$ are negative until $p$, and after $p$ all remaining entries are negative, so
\[
T^u_1>T^u_2>\dots>T^u_{n_u+1},\qquad T^u_m=-\sum_{r>m}q_{a_r}>0\quad(n_u+2\le m\le d+1).
\]
In $v$, $l\in S_v$ ($S_v$ is nonempty, as $v$ is one-handed) and $\sigma_l=-$. The first $n_v$ entries are negative, $p'$ comes next, and the later entries are negative up to $T^v_{d+1}=-q_p<0$, so
\[
T^v_m<0\quad(m\le n_v),\qquad T^v_{n_v+1}>T^v_{n_v+2}>\dots>T^v_{d+1}.
\]
By Proposition~\ref{prop:partial}, some partial sum has the sign $-\sigma_l$, so
\[
U_u\subseteq\Bigl\{q_{p'}<\sum_{i\in S_u}|q_i|\Bigr\},\qquad U_v\subseteq\Bigl\{q_{p'}>\sum_{i\in S_v}|q_i|\Bigr\},
\]
and these are disjoint as $S_u\subseteq S_v$.
\end{proof}

Which orders occur, and what they determine, is a question about chirotopes.

\begin{proposition}[chirotope data]\label{prop:chiro}
Let $\sigma$ be a Radon partition of a generic image of $d+2$ points, with $\rho$-order $l=a_1,\dots,a_{d+2}=k$.
\begin{enumerate}
\item[(i)] The Radon partitions of the image are the $d+2$ sign vectors obtained from $\sigma$ by negating its entries at $a_{j+1},\dots,a_{d+2}$, for $j=1,\dots,d+2$.
\item[(ii)] The chirotope determines the Radon partitions and, for each of them, its ends and, once one end is called $k$, its $\rho$-order and the sign $c$ (calling the other end $k$ reverses the $\rho$-order and changes the sign of $c$). Conversely, $\sigma$, its $\rho$-order and $c$, for the same choice of $k$, determine the chirotope.
\end{enumerate}
\end{proposition}

\begin{proof}
(i) Every nonzero dependency is a multiple of $B$, which has a zero, or of $A+sB$ for some $s\in\R$, and
\[
(A+sB)_i=A_i(1+s\rho_i)\quad(i\ne k),\qquad (A+sB)_k=sB_k .
\]
For $s>0$ the signs are $\sigma$. For $s<0$, $s\ne-1/\rho_i$,
\[
\sgn(A+sB)_i\ne\sigma_i\iff i=k\ \text{ or }\ \rho_i>-1/s,
\]
a final segment $a_{j+1},\dots,a_{d+2}$ with $1\le j\le d+1$ (as $\rho_l=0$), and every such $j$ occurs as $s$ runs from $0$ to $-\infty$. Negative multiples give the same partitions.

(ii) \emph{Ends and $c$.} By definition, $C^{(m)}_i$ is, up to a known sign, the chirotope entry of the $d$-set avoiding $i$ and $m$. The edges of the $\sigma$-sector are the multiples of those $C^{(m)}$ whose signs agree with $\pm\sigma$ off $m$; conversely, if $C^{(m)}$ agrees with $\pm\sigma$ off $m$, then $C^{(m)}\pm\epsilon w'$ (as in the proof of Lemma~\ref{lem:nongeneric}) has the signs $\pm\sigma$. So the Radon partitions are the sign vectors that agree with $\pm\sgn C^{(m)}$ off $m$ for some $m$, and their ends are these $m$. As $C^{(k)}=\alpha A$ and $\sgn A_i=\sigma_i$,
\[
c=(-1)^k\sigma_k\,\sigma_i\sgn C^{(k)}_i\qquad(\text{any }i\ne k).
\]

\emph{The $\rho$-order.} For $i\ne k,l$, $C^{(i)}$ is a multiple of $A-B/\rho_i$, whose entries are
\[
(A-B/\rho_i)_j=A_j\Bigl(1-\frac{\rho_j}{\rho_i}\Bigr)\quad(j\ne k),\qquad (A-B/\rho_i)_k=-\frac{B_k}{\rho_i}.
\]
So, up to a global sign, $C^{(i)}$ differs from $\sigma$ off $i$ exactly on $D_i=\{k\}\cup\{j:\rho_j>\rho_i\}$ or on its complement, and $D_i$ is the one containing $k$. Since $\rho_j>\rho_i\iff j\in D_i$, this gives the $\rho$-order.

\emph{The converse.} The dependency vanishing at $m$ is $A$, $B$ or $A-B/\rho_m$, whose signs are given by $\sigma$ and the $\rho$-order, and it is a multiple of $C^{(m)}$; so the chirotope entries of the $d$-sets avoiding $m$ are determined up to one unknown sign $\pm_m$, common to all of them. Every chirotope entry is reached in this way, and the entry of the $d$-set avoiding two points $m\ne m'$ is reached twice, from $C^{(m)}$ and from $C^{(m')}$; comparing the two fixes the product $\pm_m\pm_{m'}$. As this holds for every pair, all the unknown signs are determined by one of them, so the chirotope is determined up to a global sign, which $c$ fixes.
\end{proof}

For a set $X$ of points let $\sigma^X$ be $\sigma$ with its entries in $X$ negated. By (i), up to a global sign the Radon partitions of the image are
\[
\sigma^X,\qquad X=\{a_1,\dots,a_j\},\quad 0\le j\le d+1 .
\]
Since $\sigma^X=\pm\sigma^Y$ exactly when $Y=X$ or $Y$ is the complement of $X$, two images sharing $\sigma$ share a second Radon partition if and only if
\begin{equation}\label{eq:segments}
\parbox{0.82\textwidth}{a nonempty proper initial segment of the $\rho$-order of one equals, as a set, an initial or a final segment of the $\rho$-order of the other.}
\end{equation}

Every $\rho$-order with enough sign changes occurs, with any $\rho$-values; Propositions~\ref{prop:decide} and~\ref{prop:notchiro} use this freedom.

\begin{lemma}[realizing an order]\label{lem:realize}
Let $\sigma\in\{+,-\}^{d+2}$.
\begin{enumerate}
\item[(i)] If $A,B\in\R^{d+2}$ each sum to zero, $A_k=0=B_l$ with $k\ne l$, both have the signs $\sigma$ off these zeros, and the ratios $\rho_i=B_i/A_i$, $i\ne k$, are distinct, then there is a generic image whose $\sigma$-sector has the edges $A$ and $B$.
\item[(ii)] Let $a_1,\dots,a_{d+2}$ list the points. There is a generic image with Radon partition $\sigma$ and $\rho$-order $a_1,\dots,a_{d+2}$ if and only if the signs $\sigma_{a_1},\dots,\sigma_{a_{d+2}}$ change at least twice along the list. In that case $0<\rho_{a_2}<\dots<\rho_{a_{d+1}}$ can be any numbers, and $c$ either sign.
\end{enumerate}
\end{lemma}

\begin{proof}
(i) Let $W$ be the plane spanned by $A$ and $B$. It lies in the hyperplane $\sum_iw_i=0$, and since
\[
(xA+yB)_i=A_i(x+y\rho_i)\quad(i\ne k),\qquad (xA+yB)_k=yB_k,
\]
with the $\rho_i$ distinct, no nonzero vector of $W$ has two zero entries. Let $\tx_1,\dots,\tx_{d+2}$ be the rows of a $(d+2)\times d$ matrix whose columns span $W^\perp$, the last column being $(1,\dots,1)$, which lies in $W^\perp$ as every vector of $W$ sums to zero. Their dependencies are exactly $W$, so this is an image, and it is generic, since $d$ dependent rows would give a dependency with two zero entries. As $A$ and $B$ have the signs $\sigma$ off their zeros, they span the $\sigma$-sector.

(ii) Write $l=a_1$, $k=a_{d+2}$, and let $\mathcal P$ and $\mathcal N$ be the sets of points $i\ne k$ with $\sigma_i=\sigma_k$ and with $\sigma_i=-\sigma_k$. An image whose $\sigma$-sector has the edges $A$ and $B$, with given $\rho_i$, has $A_k=0$ and $B_i=\rho_iA_i$ for $i\ne k$, so it is described by the numbers $\omega_i=|A_i|>0$, $i\ne k$, with $A_i=\sigma_i\omega_i$. As
\[
\sum_iA_i=\sigma_k\Bigl(\sum_{i\in\mathcal P}\omega_i-\sum_{i\in\mathcal N}\omega_i\Bigr),\qquad B_k=-\sum_{i\ne k}\rho_iA_i=-\sigma_k\Bigl(\sum_{i\in\mathcal P}\rho_i\omega_i-\sum_{i\in\mathcal N}\rho_i\omega_i\Bigr),
\]
the conditions $\sum_iA_i=0$ and $\sgn B_k=\sigma_k$ say
\[
\sum_{i\in\mathcal P}\omega_i=\sum_{i\in\mathcal N}\omega_i,\qquad \sum_{i\in\mathcal P}\rho_i\omega_i<\sum_{i\in\mathcal N}\rho_i\omega_i .
\]
Conversely, by (i), any such $\omega_i$ and distinct $\rho_i$ with $\rho_l=0$ give an image, and its mirror image has the opposite $c$. Normalizing both totals to $1$, the conditions ask for weights on $\mathcal P$ and on $\mathcal N$ under which the mean of $\rho$ is smaller on $\mathcal P$. Such weights exist exactly when some point of $\mathcal P$ has a smaller $\rho$ than some point of $\mathcal N$ (put nearly all the weight on these two points).

So the order is realizable exactly when some point of sign $\sigma_k$ comes before some point of sign $-\sigma_k$ in the list. As the list ends with $k$, this means that the signs change at least twice.
\end{proof}

We can now say exactly what the chirotopes decide. The exceptional set $U$ depends on the image itself, through the values $\rho_i$; we replace it by a larger set that depends only on the chirotope. For a one-handed image, let
\[
\widehat U=\{q\in Q:\ \sigma_lT_m<0\text{ for some }m\},
\]
with the partial sums $T_m$ of Proposition~\ref{prop:partial}. It is a union of at most $d-1$ open polyhedral cones, determined by the chirotope (Proposition~\ref{prop:chiro}), and it contains $U$ (Proposition~\ref{prop:partial}); the two sets need not coincide.

\begin{proposition}[what the chirotopes decide]\label{prop:decide}
Let generic chirotopes $\chi_1,\dots,\chi_n$ of images of $d+2$ points share exactly one Radon partition. Some images with these chirotopes (\emph{realizations} of them) have a chiral reconstruction if and only if, for some $h\in\{+,-\}$, the sets $\widehat U_j$, $j\in I(h)$, have a common point (an empty family having every point of $Q$ in common).
\end{proposition}

\begin{proof}
If images with these chirotopes have a chiral reconstruction, then by Proposition~\ref{prop:criterion} the sets $U_j\subseteq\widehat U_j$, $j\in I(h)$, have a common point for some $h$. Conversely, let $q\in\widehat U_j$ for all $j\in I(h)$. Separating successive $\rho$-values by large factors makes $G(q,s)$, at a suitable $s$, close to a chosen partial sum $T_m$: the factors $1/(1+s\rho_i)$ are then close to $1$ for the first $m$ points of the list and close to $0$ for the others. For each $j\in I(h)$ choose $m=m_j$ with $\sigma_lT_m<0$; then $2\le m\le d$, as $T_1$ and $T_{d+1}$ have the sign $\sigma_l$. By Lemma~\ref{lem:realize}(ii) and Proposition~\ref{prop:chiro}(ii) there is an image with chirotope $\chi_j$ and $\rho_{a_{i+1}}=R^{\,i-1}$ for $1\le i\le d$, where $R=R_j>1$. At $s=R^{3/2-m}$ we have $s\rho_{a_i}\le R^{-1/2}$ for $i\le m$ and $s\rho_{a_i}\ge R^{1/2}$ for $m<i\le d+1$, so
\[
|G(q,s)-T_m|\le\sum_{i\le m}|q_{a_i}|\,\frac{s\rho_{a_i}}{1+s\rho_{a_i}}+\sum_{m<i\le d+1}\frac{|q_{a_i}|}{1+s\rho_{a_i}}\le R^{-1/2}\sum_i|q_i|,
\]
as each fraction is at most $R^{-1/2}$. So for large $R_j$, $G(q,s)$ has the sign of $T_m$, and $q\in U_j$. Take such images for $j\in I(h)$ and any images with the other chirotopes; by Proposition~\ref{prop:criterion} they have a chiral reconstruction.
\end{proof}

The test is linear: it asks for $q\in Q$ in which, for each image $j\in I(h)$, one chosen partial sum $T^{(j)}_{m_j}$ has the sign $-\sigma_{l_j}$. For each $h$ and each choice of indices $m_j\in\{2,\dots,d\}$, $j\in I(h)$, solve
\[
\max\ \delta\quad\text{subject to}\quad \sum_iq_i=0,\quad \sum_{\sigma_i=+}q_i=1,\quad \sigma_iq_i\ge\delta\ (\text{all }i),\quad \sigma_{l_j}T^{(j)}_{m_j}(q)\le-\delta\ (j\in I(h)),
\]
where $l_j$ and $T^{(j)}_m$ are the end $l$ and the partial sums of image $j$. The second constraint fixes the scale of $q$, and a feasible point with $\delta>0$ is a point of $Q$ with $\sigma_{l_j}T^{(j)}_{m_j}<0$ for all $j\in I(h)$. So some realization is chiral exactly when one of these finitely many programs has a positive optimum. When, for each $h$, the sets $\widehat U_j$, $j\in I(h)$, have no common point, every realization fails, as in Theorem~\ref{thm:C}; when they intersect, the answer may depend on the realization (Proposition~\ref{prop:notchiro}).

\begin{proof}[Proof of Theorem~\ref{thm:C} for $d\ge3$]
Let $\sigma=(+,+,-,\dots,-)$. By Lemma~\ref{lem:realize}(ii) there are generic images $u$, $v$ with the $\rho$-orders
\[
u:\ 1,3,2,4,5,\dots,d+2\qquad\qquad v:\ 3,4,1,5,\dots,d+2,2,
\]
since the signs change three times along each. Both are one-handed: the ends $(l,k)$ are $(1,d+2)$ in $u$ and $(3,2)$ in $v$, of opposite signs. They share only $\sigma$, by \eqref{eq:segments}: the nonempty proper initial segments of $u$ are
\[
\{1\},\ \{1,3\},\ \{1,2,3\},\ \{1,2,3,4\},\ \dots;
\]
those with at most two points contain $1$, but every initial or final segment of $v$ containing $1$ has at least three points; the others contain $2$ and $3$, and the only initial or final segment of $v$ containing both is the whole list. The lists have the form of Proposition~\ref{prop:orders} with
\[
p'=1,\quad p=2,\quad S_u=\{3\},\quad S_v=\{3,4\},
\]
so $U_u\cap U_v=\emptyset$.

Now add the mirror images $\bar u$ and $\bar v$. A mirror image has the same plane $W$, hence the same Radon partitions, ends, $\rho$-order and exceptional set, but the opposite preferred handedness (see after Lemma~\ref{lem:kinds}). So the four images share exactly one Radon partition, all are one-handed, and each of $I(+)$, $I(-)$ contains one of $u,\bar u$ and one of $v,\bar v$. By Proposition~\ref{prop:criterion} there is no chiral reconstruction. Only the Radon partitions, ends, $\rho$-orders and preferred handednesses were used, and by Proposition~\ref{prop:chiro} these are the same for all images with the same chirotopes.
\end{proof}

This construction does not extend to $d=2$: there the list of $v$ would be $3,4,1,2$, with only one change of sign, which Lemma~\ref{lem:realize}(ii) rules out. We use four different images instead.

\begin{figure}[ht]
\centering\includegraphics[width=0.8\textwidth]{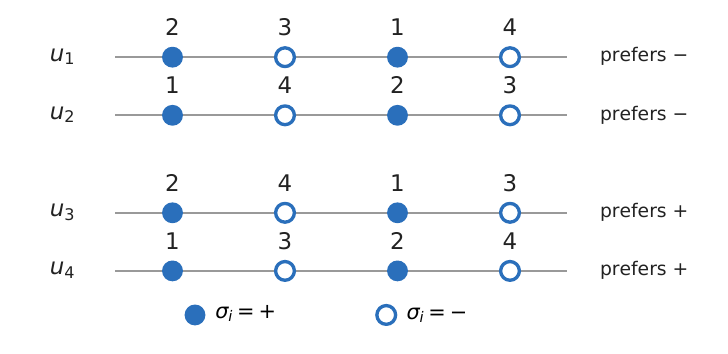}
\caption{The four images of Theorem~\ref{thm:C} for $d=2$: four points on a line, filled for $\sigma_i=+$ and open for $\sigma_i=-$. The signs alternate in every image. Images $u_1,u_2$ prefer one handedness and $u_3,u_4$ the other; within each pair the exceptional sets are disjoint.}
\label{fig:line}
\end{figure}

\begin{proof}[Proof of Theorem~\ref{thm:C} for $d=2$]
Here an image is four distinct numbers $x_1,\dots,x_4$, and its chirotope is their order. Take
\[
u_1=(2,0,1,3),\quad u_2=(0,2,3,1),\quad u_3=(2,0,3,1),\quad u_4=(0,2,1,3),
\]
whose points, read from left to right, are in the orders $2314$, $1423$, $2413$, $1324$ (Figure~\ref{fig:line}). A dependency of three points on a line gives the middle point the sign opposite to the other two. Hence an image whose points read $p_1p_2p_3p_4$ has four Radon partitions: each of $p_2$ and $p_3$ against the rest, $\{p_1,p_4\}$ against $\{p_2,p_3\}$, and $\{p_1,p_3\}$ against $\{p_2,p_4\}$. The only one common to the four images is $\sigma=(+,+,-,-)$: each pair of images shares one further partition, a different one for each pair. In each image the signs of $\sigma$ alternate along the line. Then the dependencies of $p_1p_2p_3$ and of $p_2p_3p_4$ have the signs of $\sigma$, so the ends are the outer points $p_1,p_4$, of opposite signs, and every image is one-handed.

For a one-handed image with $d=2$, write the $\rho$-order as $l,a,b,k$; then $\sigma_a=-\sigma_l$ (Remark~\ref{rem:U}), so the only middle partial sum is $T_2=q_l+q_a$, and by Proposition~\ref{prop:partial}
\[
q\in U\ \Longrightarrow\ |q_a|>|q_l| .
\]
The $\rho$-order is the order on the line read from $l$. Indeed, let $i$ be the inner point next to $l$ and $j$ the other one, and take $\sigma_l=+$, so that $\sigma$ reads $+,-,+,-$ along $l,i,j,k$. The dependency of $l,j,k$ gives the middle point $j$ the sign opposite to $l$ and $k$, so it has the signs $\pm(+,-,+)$ on $(l,j,k)$, which differ from $\sigma=(+,+,-)$ exactly on $\{j,k\}$ or on $\{l\}$. By the proof of Proposition~\ref{prop:chiro}(ii), $D_i=\{j,k\}$, so $\rho_i<\rho_j$.

For our images we take as $k$ the outer point in $\{1,2\}$ (the handedness $e$ does not depend on which end is called $k$). Then the smallest index $i\ne k$ is also in $\{1,2\}$, so $\sigma_k=\sigma_i=+$, and $C^{(k)}_i=-\det\bigl((x_3,1),(x_4,1)\bigr)=x_4-x_3$; by the proof of Proposition~\ref{prop:chiro}(ii),
\[
c=(-1)^k\sigma_k\sigma_i\sgn C^{(k)}_i=(-1)^k\sgn(x_4-x_3).
\]
This gives:
\begin{center}\small
\begin{tabular}{c|c|c|c|c|c|c}
image & order & ends $k,l$ & list $l,a,b,k$ & $c$ & $e=c\sigma_l$ & $q\in U$ implies\\\hline
$u_1$ & $2314$ & $2,4$ & $4,1,3,2$ & $+$ & $-$ & $|q_1|>|q_4|$\\
$u_2$ & $1423$ & $1,3$ & $3,2,4,1$ & $+$ & $-$ & $|q_2|>|q_3|$\\
$u_3$ & $2413$ & $2,3$ & $3,1,4,2$ & $-$ & $+$ & $|q_1|>|q_3|$\\
$u_4$ & $1324$ & $1,4$ & $4,2,3,1$ & $-$ & $+$ & $|q_2|>|q_4|$
\end{tabular}
\end{center}
So $I(+)=\{u_1,u_2\}$ and $I(-)=\{u_3,u_4\}$, and a common point of the exceptional sets of either pair would have $|q_1|+|q_2|>|q_3|+|q_4|$. But $q_1,q_2>0>q_3,q_4$ and $\sum_iq_i=0$ give $|q_1|+|q_2|=|q_3|+|q_4|$. By Proposition~\ref{prop:criterion} there is no chiral reconstruction. Only the orders were used.
\end{proof}

Feasibility, however, depends on more than the chirotopes.

\begin{proposition}[chirotopes do not decide]\label{prop:notchiro}
For every $d\ge2$ there are four generic chirotopes sharing exactly one Radon partition, and two ratios $r,r'$ of $\rho$-values, one in each of two of the images, such that images with these chirotopes have a chiral reconstruction if and only if $r+r'<1$. Every pair $(r,r')$ in $(0,1)^2$ occurs.
\end{proposition}

\begin{proof}
Let $J=\{5,\dots,d+2\}$, empty for $d=2$ (in the lists below, $J$ stands for its elements in increasing order), and $\sigma=(+,+,-,-,+,\dots,+)$. By Lemma~\ref{lem:realize}(ii) there are generic images with the $\rho$-orders
\[
1:\ 2,J,3,1,4\qquad 2:\ 1,J,4,2,3\qquad 3:\ 2,J,4,1,3\qquad 4:\ 2,J,3,1,4,
\]
along each of which the signs change three times, with preferred handedness $-,-,+,+$ respectively, and with any $\rho$-values in these orders. Their chirotopes $\chi_1,\dots,\chi_4$ depend only on the lists and the preferred handedness (Proposition~\ref{prop:chiro}(ii)). All four are one-handed ($\sigma_l=+$, $\sigma_k=-$), so $I(+)=\{1,2\}$ and $I(-)=\{3,4\}$. In images $3$ and $4$ the lists read $l,J,a,b,k$ with $l=2$, $b=1$, and $a=4$, respectively $a=3$. Let $r$ be the ratio $\rho_a/\rho_b$ of image $3$, and $r'$ that of image $4$; they can be any two numbers in $(0,1)$.

The four images share only $\sigma$, by \eqref{eq:segments}: the nonempty proper initial segments of list~$1$ contain $2$ but not $4$, and the only initial or final segment of list~$2$ with this property is $\{2,3\}$. It is an initial segment of list~$1$ only if $J=\emptyset$, and then it is neither an initial nor a final segment of list~$3$, which reads $2,4,1,3$.

Write $q_J=\sum_{m\in J}q_m\ge0$, so that $|q_3|+|q_4|=q_1+q_2+q_J$ for $q\in Q$. By Proposition~\ref{prop:criterion}, the images have a chiral reconstruction if and only if $U_1\cap U_2$ or $U_3\cap U_4$ is nonempty. The first is always empty. For the second, $U_3$ bounds $|q_4|$ from below by about $rq_1$, and $U_4$ bounds $|q_3|$ from below by about $r'q_1$, while $|q_3|+|q_4|$ is close to $q_1$ when $q_2$ and $q_J$ are small; both bounds can hold exactly when $r+r'<1$.

\emph{Images $1$ and $2$.} Along each list the only partial sum that can be negative is the one ending at the first point of sign $-$, so by Proposition~\ref{prop:partial}
\[
U_1\subseteq\{|q_3|>q_2+q_J\},\qquad U_2\subseteq\{|q_4|>q_1+q_J\}.
\]
A common point would have $|q_3|+|q_4|>q_1+q_2+2q_J$, which is impossible. So $U_1\cap U_2=\emptyset$, whatever the $\rho$-values.

\emph{Images $3$ and $4$ when $r+r'\ge1$.} In both images $q_l,q_m,q_b>0>q_a$ ($m\in J$). With $\varphi_i=1/(1+s\rho_i)$ and $s>0$ we have $1>\varphi_a$, $\varphi_m>\varphi_a$ and $\varphi_b/\varphi_a>\rho_a/\rho_b$, so
\[
G=q_l+\sum_{m\in J}q_m\varphi_m+q_a\varphi_a+q_b\varphi_b>\varphi_a\Bigl(q_l+q_J-|q_a|+\frac{\rho_a}{\rho_b}\,q_b\Bigr).
\]
As $G<0$ for some $s$ when $q$ is in the exceptional set,
\[
U_3\subseteq\{|q_4|>q_2+q_J+rq_1\},\qquad U_4\subseteq\{|q_3|>q_2+q_J+r'q_1\}.
\]
A common point would have $|q_3|+|q_4|>2q_2+2q_J+(r+r')q_1$, and for $r+r'\ge1$ the right-hand side is at least $q_1+q_2+q_J$, which is impossible. So $U_3\cap U_4=\emptyset$, and there is no chiral reconstruction.

\emph{Images $3$ and $4$ when $r+r'<1$.} Choose $\delta>0$ with $r+r'+2\delta<1$, and put
\[
q_1=1,\qquad |q_4|=r+\delta,\qquad |q_3|=1-r-\delta+q_2+q_J,
\]
with $q_2$ and the $q_m$, $m\in J$, positive and small, to be chosen. Start with $q_2=q_J=0$, a point on the boundary of $Q$. Then $|q_4|>r$ and $|q_3|>r'$, that is, $|q_a|>(\rho_a/\rho_b)\,q_b$ in both images, so $g(s)=q_a\varphi_a+q_b\varphi_b$ has
\[
\lim_{s\to\infty}s\,g(s)=\frac{q_a}{\rho_a}+\frac{q_b}{\rho_b}=-\frac1{\rho_a}\Bigl(|q_a|-\frac{\rho_a}{\rho_b}\,q_b\Bigr)<0 .
\]
So $g(s)<0$ for all large $s$; fix such an $s_3$ in image $3$ and such an $s_4$ in image $4$. Since $G=q_2+\sum_{m\in J}q_m\varphi_m+g$ depends continuously on $q_2$ and the $q_m$, it is still negative at $s_3$ in image $3$ and at $s_4$ in image $4$ when these are positive and small. Then $q\in U_3\cap U_4$, and the images have a chiral reconstruction.
\end{proof}

\begin{figure}[ht]
\centering\includegraphics[width=0.9\textwidth]{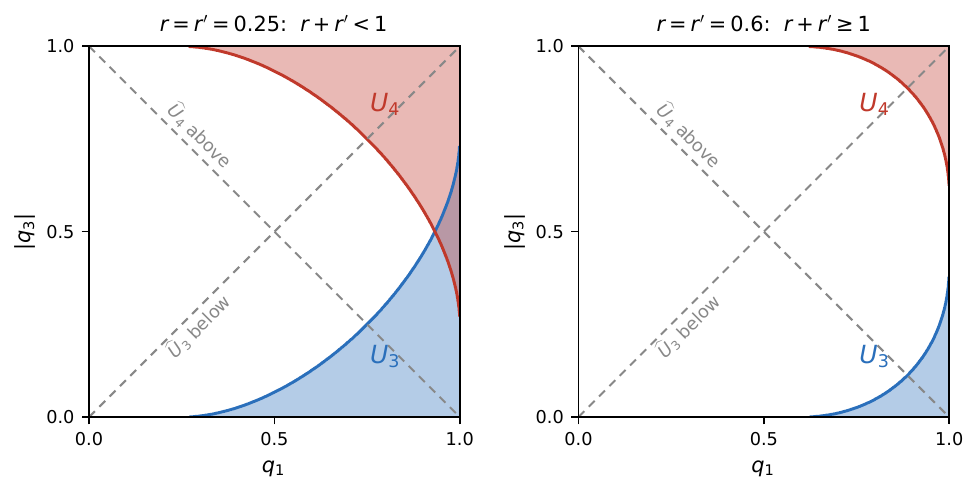}
\caption{The exceptional sets $U_3$ and $U_4$ in the proof of Proposition~\ref{prop:notchiro} for $d=2$. A scene is a point $(q_1,|q_3|)$ of the square, with $q$ scaled so that $q_1+q_2=|q_3|+|q_4|=1$. The sets $\widehat U_3$ (below the rising dashed line) and $\widehat U_4$ (above the falling one) are determined by the chirotopes; they are the same in both panels, and they intersect. The sets $U_3\subseteq\widehat U_3$ and $U_4\subseteq\widehat U_4$ depend on $r$ and $r'$: they intersect when $r+r'<1$ (left) and are disjoint when $r+r'\ge1$ (right). Neither is convex (Remark~\ref{rem:U}).}
\label{fig:square}
\end{figure}

This proves Theorem~\ref{thm:D}: images with $r+r'<1$ and images with $r+r'\ge1$ have the same chirotopes. For $d=2$, where an image is four numbers $x_i$ on a line read in the order $l,a,b,k$, the ratio $r$ is the cross-ratio
\[
r=\frac{\rho_a}{\rho_b}=\frac{(x_k-x_b)(x_a-x_l)}{(x_b-x_l)(x_k-x_a)},
\]
by the dependencies of three points on a line. Figure~\ref{fig:square} shows the sets $U_3$ and $U_4$ in this case.

\section{Questions}\label{sec:questions}

\begin{itemize}
\item \emph{The exceptional sets.} By Proposition~\ref{prop:criterion}, infeasibility means that for each $h$ the convex cones $Q\setminus U_j$, $j\in I(h)$, cover $Q$ (Remark~\ref{rem:U}). Is there a number $N(d)$ such that images sharing exactly one Radon partition and having no chiral reconstruction always contain $N(d)$ images that already have none? By Theorems~\ref{thm:B} and~\ref{thm:C}, $N(d)\ge4$ for every $d\ge2$; Helly's theorem does not apply, since the $U_j$ need not be convex; for $d=2$, none of them is (Remark~\ref{rem:U}).
\item \emph{All realizations.} By Proposition~\ref{prop:decide} the chirotopes decide whether some realization is chiral; when are all of them? This holds if, for some $h$, the images in $I(h)$ admit a common nonzero $q$ in the closure of $Q$ such that, in each of them, $q_l=q_k=0$ and all partial sums $T_m$ have the sign $-\sigma_l$ or vanish (with $l$, $k$ and $T_m$ those of the image): then $\sigma_lG(q,s)<0$ for all $s>0$ in each of these images, whatever its $\rho$-values, and small perturbations of $q$ into $Q$ lie in all their exceptional sets. For $d=2$ the condition says that these images have the same two inner points, and letting the cross-ratios tend to $1$ shows that it is also necessary. Is it necessary for $d\ge3$?
\item \emph{More points.} For more than $d+2$ points, Lemma~\ref{lem:dep} still holds, so positive depths mean a scene dependency space $L$ and positive diagonal matrices $D_j$ with $D_jL\subseteq W_j$; every $d+2$ of the points must share a Radon partition in all images. But incidence is no longer automatic: two photographs ($d=3$) of eight or more points must already satisfy the epipolar equations $\tx_i'^{\,T}F\tx_i=0$ for a rank-two $F$ \cite{HZ}, and Werner observed that combinatorial conditions are then necessary but not always sufficient \cite{Werner03b}. Are two images of $d+3$ points chirally reconstructible whenever they are reconstructible and every $d+2$ of their points share a Radon partition?
\end{itemize}

\paragraph{Computational checks.} The proofs do not use a computer. Every example is checked in exact arithmetic by the script \texttt{verify\_theorem3.py}, an ancillary file of the arXiv version. Numerical searches over scenes and cameras, which are evidence rather than proof, agreed with every claim of feasibility and infeasibility made here.

\section*{Disclosure on AI use}
Claude  was used  in developing this paper: to search for and check proofs and counterexamples, to write and run the verification code, and revise the text. The author has checked every proof and computation. The author assumes responsibility for all content.


{\small
\begin{thebibliography}{9}
\bibitem{APST} S.~Agarwal, A.~Pryhuber, R.~Sinn, R.~R.~Thomas. The chiral domain of a camera arrangement. \emph{J.\ Math.\ Imaging Vision} 64:948--967, 2022. \doi{10.1007/s10851-022-01101-2}.
\bibitem{OMbook} A.~Bj\"orner, M.~Las~Vergnas, B.~Sturmfels, N.~White, G.~M.~Ziegler. \emph{Oriented Matroids}, 2nd edition. Cambridge University Press, 1999.
\bibitem{Hartley98} R.~Hartley. Chirality. \emph{Int.\ J.\ Comput.\ Vis.} 26(1):41--61, 1998. \doi{10.1023/A:1007984508483}.
\bibitem{HZ} R.~Hartley, A.~Zisserman. \emph{Multiple View Geometry in Computer Vision}, 2nd edition. Cambridge University Press, 2004.
\bibitem{Karlin} S.~Karlin. \emph{Total Positivity}, Vol.~I. Stanford University Press, 1968.
\bibitem{PST} A.~Pryhuber, R.~Sinn, R.~R.~Thomas. Existence of two view chiral reconstructions. \emph{SIAM J.\ Appl.\ Algebra Geom.} 6(1):41--76, 2022. \doi{10.1137/20M1381848}.
\bibitem{Radon} J.~Radon. Mengen konvexer K\"orper, die einen gemeinsamen Punkt enthalten. \emph{Math.\ Ann.} 83:113--115, 1921.
\bibitem{Werner03a} T.~Werner. Constraint on five points in two images. In \emph{Proc.\ IEEE Conf.\ Computer Vision and Pattern Recognition}, 203--208, 2003. \doi{10.1109/CVPR.2003.1211471}.
\bibitem{Werner03b} T.~Werner. Combinatorial constraints on multiple projections of a set of points. In \emph{Proc.\ IEEE Int.\ Conf.\ Computer Vision}, 1011--1016, 2003. \doi{10.1109/ICCV.2003.1238459}.
\end{thebibliography}
}
\end{document}